\documentclass[a4paper, 12pt]{article}

\usepackage[utf8]{inputenc}
\usepackage[russian, english]{babel}
\usepackage[T1]{fontenc}
\usepackage[a4paper, margin=1.9cm]{geometry}
\usepackage{libertine} 
\usepackage{inconsolata} 

\usepackage{amsmath, amsthm, amssymb}
\usepackage{graphicx}
\usepackage{tikz}
\usetikzlibrary{arrows.meta}
\usepackage{enumerate}
\usepackage{authblk}
\usepackage{thmtools}
\usepackage{thm-restate}
\usepackage{float}
\usepackage{tablefootnote}
\usepackage{booktabs}
\usepackage{microtype}
\usepackage{mathtools}
\usepackage[nocompress]{cite}
\usepackage[colorlinks=true, citecolor=red]{hyperref}

\declaretheorem[name=Theorem]{theorem}
\declaretheorem[name=Lemma, sibling=theorem]{lemma}

\let\le\leqslant
\let\ge\geqslant

\newcommand{\Z}{\mathbb Z}
\newcommand{\R}{\mathbb R}

\title{Colouring Euclidean spaces}

\author{James Davies\thanks{
The author was supported by the Alexander von Humboldt Foundation in the framework of the Alexander von Humboldt Professorship of Daniel Kráľ endowed by the Federal Ministry of Education and Research.}}

\affil{Leipzig University, Germany}
\date{}

\begin{document}

\maketitle

\begin{abstract}
We present a surprisingly simple probabilistic proof that
$\chi(\R^d)\le\left(\frac{3\sqrt3}{2}+o(1)\right)^d$.
\end{abstract}

\section{Introduction}

Write $\chi(\R^d)$ for the least number of colours needed to colour
$\R^d$ so that points at distance $1$ receive different colours.
In 1972, Larman and Rogers \cite{larman1972realization} proved that $\chi(\R^d)\le  \left(3+o(1)\right)^d$ (see also another proof of Prosanov \cite{prosanov2020new}).
Their proof also gave the lower bound of $\left(3+o(1)\right)^{-d}$ for $m_1(\R^d)$, the supremum of the upper densities of Lebesgue
measurable subsets of $\R^d$ avoiding distance $1$.

A recent paper of Hoffman \cite{Hoffman2026} improves the exponential base to $3\sqrt3/2 \approx 2.598$.
We present a surprisingly simple probabilistic proof.
We do not optimize the constants.

\begin{theorem}\label{thm:intro-upper-bound}
For every integer $d\ge2$,
\[
\chi(\R^d)\le41d\log d\left(\frac{3\sqrt3}{2}\right)^d,
\qquad
m_1(\R^d)\ge\frac14\left(\frac{2}{3\sqrt3}\right)^d.
\]
\end{theorem}

For lower bounds, Frankl and Wilson \cite{frankl1981intersection} proved a conjecture of Erd{\H{o}}s \cite{Erdos1975} showing that $\chi(\R^d)$ grows exponentially.
Erd{\H{o}}s \cite{Erdos1981} further asked whether $\lim_{d\to \infty} \chi(\R^d)^{1/d}$ exists, and if so what its value is.
Raigorodskii \cite{raigorodskii2000chromatic} further improved the lower bound to $(1.239+o(1))^d$.
Both of these proofs gave corresponding upper bounds for $m_1(\R^d)$ and Bachoc, Passuello, and Thiery \cite{bachoc2015density} further improved this to $m_1(\R^d) \le (1.268+o(1))^{-d}$.
A very recent result \cite{davies2026measurable,davies2026m1} improved this to $m_1(\R^d) \le (2+o(1))^{-d}$.
Davies \cite{davies2026measurable} recently proved that $\chi(\R^d) \ge 1/m_1(\R^d)$ for $d\ge 4$, thus proving $\chi(\R^d) \ge (2+o(1))^d$.

\section{Proof}\label{sec:euclidean-upper-bound}

We write $B(x,r)$ and $\overline B(x,r)$ for the open and closed balls of radius $r$ centred at $x$.

To prove the upper bound on $\chi(\R^d)$ in Theorem~\ref{thm:intro-upper-bound} we require the following strengthening of the bound on $m_1(\R^d)$.
Prosanov \cite{prosanov2020new} proved a similar result in their proof of the $\left(3+o(1)\right)^d$ upper bound, but with density about $3^{-d}$.

\begin{lemma}\label{lem:periodic-set}
For every integer $d\ge2$ and every $0\le\varepsilon<1/2$, there exists
a unit distance avoiding open set $A\subseteq\R^d$ with period $2\Z^d$ such that
\[
A_\varepsilon:=\{x\in A:\overline B(x,\varepsilon)\subseteq A\}
\]
has density at least
\[
\frac14\left(\frac{2}{3\sqrt3}\right)^d
\left(\frac{1-2\varepsilon}{1+2\varepsilon}\right)^d.
\]
\end{lemma}

Taking $\varepsilon=0$ in Lemma~\ref{lem:periodic-set} gives the bound on $m_1(\R^d)$ in Theorem~\ref{thm:intro-upper-bound}.
Similarly to Prosanov's \cite{prosanov2020new} proof,
to bound $\chi(\R^d)$, we shall cover $\R^d$ by translates of $A$.
We give a probabilistic proof of this step.
Since $A$ has period $2\Z^d$, it is enough to consider some cover of $[0,2]^d\subset \R^d$ by a finite collection of $\varepsilon$-balls.
By taking the translates of $A$ randomly, union bound and the positive density of $A_\varepsilon$ allows us to ensure that, with positive probability, each such ball is contained in at least one of the translates.

\begin{proof}[Proof of Theorem~\ref{thm:intro-upper-bound} assuming Lemma~\ref{lem:periodic-set}.]
Apply Lemma~\ref{lem:periodic-set} with $\varepsilon=1/(8d)$.
By Bernoulli's inequality, $A_\varepsilon$ has density at least
\[
\frac14\left(\frac{2}{3\sqrt3}\right)^d
\left(\frac{1-1/(4d)}{1+1/(4d)}\right)^d
\ge\frac14\left(\frac{2}{3\sqrt3}\right)^d
\left(1-\frac1{2d}\right)^d
\ge\frac18\left(\frac{2}{3\sqrt3}\right)^d
=:p.
\]
Therefore, a translate $A+t$, with $t$ chosen uniformly at random in $[0,2)^d$, contains any fixed $\varepsilon$-ball with probability at least $p$.
Every point of $\R^d$ is within distance $\sqrt d/(8d^2) < \varepsilon$ of $\Z^d/(4d^2)$.
So, modulo $2\Z^d$, we may cover $\R^d$ by $N:=(8d^2)^d$ balls of radius $\varepsilon$.
Note that $\log N\le5d\log d$.

Take
\[
k:=1+ \left\lfloor\frac{\log N}{p}\right\rfloor 
\le1+\frac{\log N}{p}
\le1+40d\log d\left(\frac{3\sqrt3}{2}\right)^d
\le41d\log d\left(\frac{3\sqrt3}{2}\right)^d
\]
independent random translates of $A$.
By union bound, the probability that one of the $N$ balls is
contained in none of the translates is at most
\[
N(1-p)^k\le Ne^{-kp}<Ne^{-\log N} =1.
\]
We may therefore choose $k$ translates covering all of $\R^d$.
Colour each point by the first translate containing it.
Since each translate avoids unit distances, this is a proper colouring, as desired.
\end{proof}

It remains to prove Lemma~\ref{lem:periodic-set}.
The proof shall proceed by taking a random collection of open balls of radius $1/2$ and then trimming them so that the resulting set avoids unit distances.

\begin{proof}[Proof of Lemma~\ref{lem:periodic-set}.]
Fix $d\ge2$ and $0\le\varepsilon<1/2$.

Consider a finite collection of distinct centres in $[0,2)^d$, repeated with
period $2\Z^d$, and put an open ball of radius $1/2$ at each.
For every pair of centres, cut both balls so that they retain only the points
on their centre's side of the perpendicular bisector at distance more than
$1/2$ from it. Let $A_a$ be the piece retained at a centre $a$, and let
$A$ be the union of these pieces.
Only centres at distance less than $2$ can trim a ball, so each piece is open.
In particular, a centre's nonzero translates by $2\Z^d$ do not trim its ball.
Within a piece, distances are less than $1$.
Between pieces, distances exceed $1$.
Thus $A$ is a unit distance avoiding open set with period $2\Z^d$.
See Figure~\ref{fig:trimming} for an illustration.

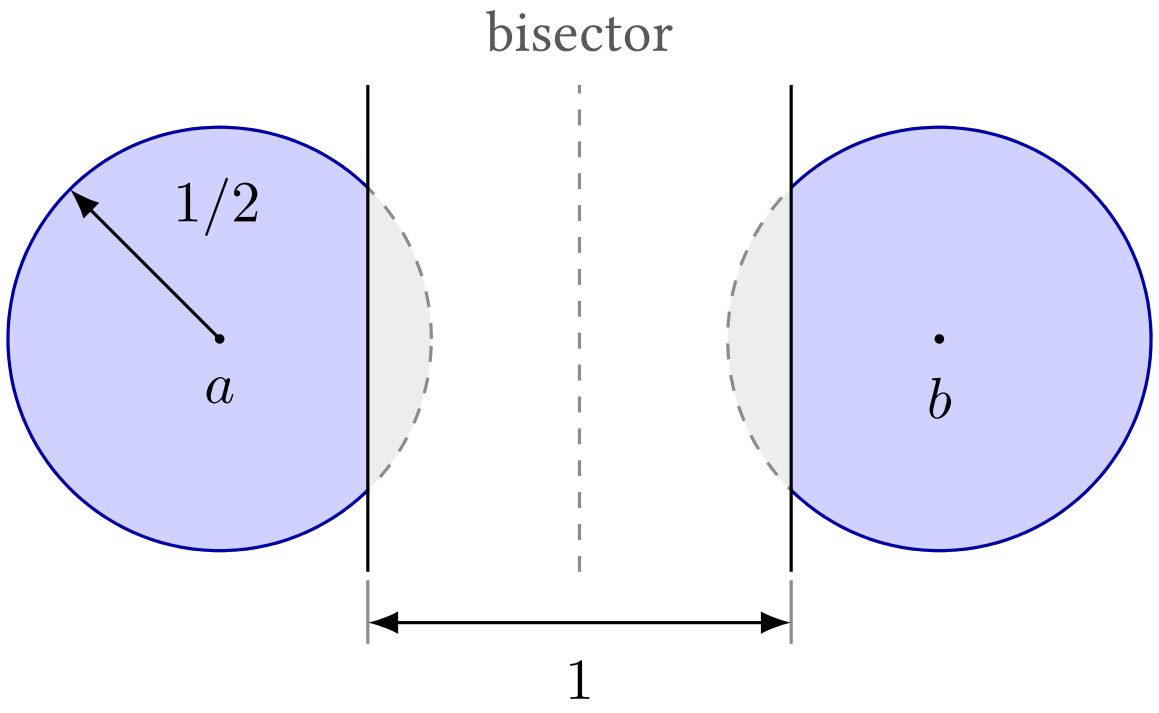
\begin{figure}[htbp]
\centering
\begin{tikzpicture}[x=2.8cm,y=2.8cm,line width=0.6pt,>=Latex,font=\small]
  \path[use as bounding box] (-1.40,-0.76) rectangle (1.40,0.96);
  \fill[black!7] (-0.85,0.15) circle (0.5);
  \fill[black!7] (0.85,0.15) circle (0.5);
  \draw[black!45,dashed] (-0.85,0.15) circle (0.5);
  \draw[black!45,dashed] (0.85,0.15) circle (0.5);
  \begin{scope}
    \clip (-1.4,-0.4) rectangle (-0.5,0.7);
    \filldraw[fill=blue!18,draw=blue!65!black]
      (-0.85,0.15) circle (0.5);
  \end{scope}
  \begin{scope}
    \clip (0.5,-0.4) rectangle (1.4,0.7);
    \filldraw[fill=blue!18,draw=blue!65!black]
      (0.85,0.15) circle (0.5);
  \end{scope}
  \draw[black!45,dashed] (0,-0.40) -- (0,0.75);
  \node[above=2pt,text=black!65] at (0,0.75) {bisector};
  \draw (-0.5,-0.40) -- (-0.5,0.75);
  \draw (0.5,-0.40) -- (0.5,0.75);
  \fill (-0.85,0.15) circle (0.9pt);
  \fill (0.85,0.15) circle (0.9pt);
  \node[below=3pt] at (-0.85,0.15) {$a$};
  \node[below=3pt] at (0.85,0.15) {$b$};
  \draw[->] (-0.85,0.15) -- (-1.203553,0.503553)
    node[midway,above right=1pt] {$1/2$};
  \draw[black!45] (-0.5,-0.42) -- (-0.5,-0.57);
  \draw[black!45] (0.5,-0.42) -- (0.5,-0.57);
  \draw[<->] (-0.5,-0.52) -- (0.5,-0.52)
    node[midway,below=3pt] {$1$};
\end{tikzpicture}
\small
\caption{The blue regions survive the cuts from one pair of centres.
Distances within a piece are below $1$, while distances
between pieces exceed $1$. Other centres may trim them further.}
\label{fig:trimming}
\end{figure}

To estimate how much survives with an $\varepsilon$-ball around it,
we first consider the removal of a single point.
Fix a centre $a$ and a point $a+x$ with $\|x\|<1/2$.
Write another centre as $a+su$, where $s>0$ and $\|u\|=1$.
The bisector has $u$-coordinate $s/2$ relative to $a$, so the cut
keeps $a+x$ precisely when
\[
x\cdot u<\frac{s-1}2.
\]
If this centre removes $a+x$, then $s-1\le2x\cdot u$, and hence
\[
\begin{aligned}
\left\|su-\frac32x\right\|^2
&=s^2-\frac32s(2x\cdot u)+\frac94\|x\|^2\\
&\le s^2-\frac32s(s-1)+\frac9{16}\\
&=\frac{27}{16}-\frac12\left(s-\frac32\right)^2\\
&\le \frac{27}{16}.
\end{aligned}
\]
Hence, every centre whose cut removes $a+x$ lies in the ball
of radius $3\sqrt3/4$ centred at $a+3x/2$.
Now put $r:=(1-2\varepsilon)/2$, and $R:= (1+2\varepsilon) 3\sqrt3/4$.
Fix $a+x$ with $\|x\|<r$.
The closed ball $\overline B(a+x,\varepsilon)$ lies inside the original
ball with centre $a$.
If a centre $b$ has a cut removing a point $a+y$ of this closed ball,
the preceding estimate and the triangle inequality give
\[
\left\|b-\left(a+\frac32x\right)\right\|
\le
\left\|b-\left(a+\frac32y\right)\right\|+\frac32\|y-x\|
\le \frac{3\sqrt3}{4}+\frac32\varepsilon
\le R.
\]
The possible positions of a centre whose cut removes some point of
$\overline B(a+x,\varepsilon)$ therefore lie in the ball of radius $R$ centred at $a+3x/2$. In particular, the set of such positions has volume at most
\[
W:=v_dR^d,
\]
where $v_d$ is the volume of the unit ball in $\R^d$.
See Figure~\ref{fig:forbidden-centres} for an illustration.

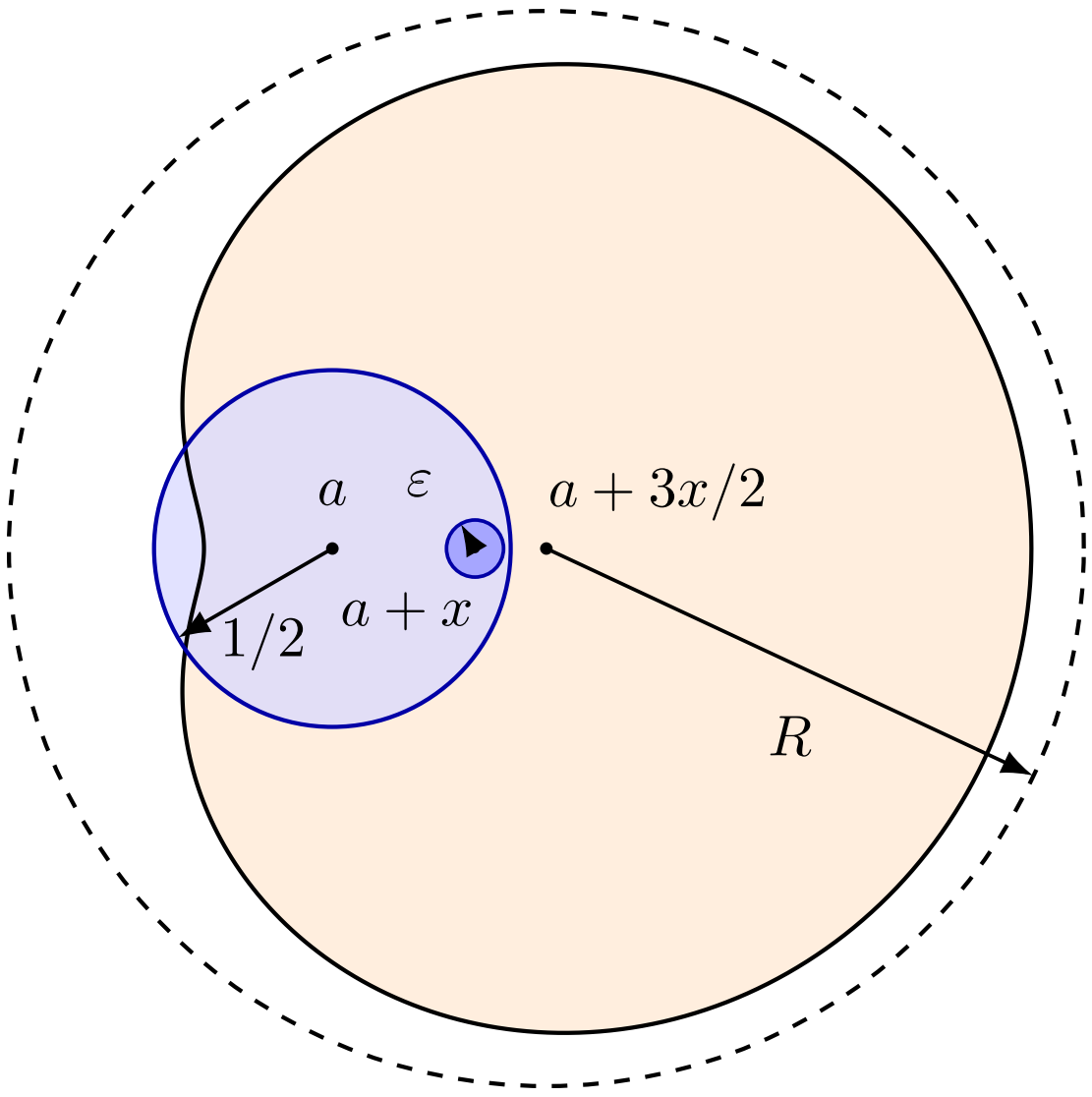
\begin{figure}[!htbp]
\centering
\begin{tikzpicture}[x=2.4cm,y=2.4cm,
  line width=0.7pt,>=Latex,font=\small,text=black]
  \path[use as bounding box]
    (-1.00,-1.60) rectangle (2.22,1.60);

  \pgfmathsetmacro{\ballepsilon}{0.08}
  \pgfmathsetmacro{\pointoffset}{0.4}
  \pgfmathsetmacro{\boundradius}{3*sqrt(3)/4}
  \pgfmathsetmacro{\enclosingradius}{\boundradius*(1+2*\ballepsilon)}
  \coordinate (a) at (0,0);
  \coordinate (p) at (\pointoffset,0);
  \coordinate (c) at ({1.5*\pointoffset},0);

  \fill[orange!13]
    plot[domain=0:360,samples=361,variable=\t]
      ({(1+2*\ballepsilon+2*\pointoffset*cos(\t))*cos(\t)},
       {(1+2*\ballepsilon+2*\pointoffset*cos(\t))*sin(\t)}) -- cycle;

  \fill[blue!15,fill opacity=0.75]
    (a) circle (0.5);

  \draw[black,line width=0.8pt]
    plot[domain=0:360,samples=361,variable=\t]
      ({(1+2*\ballepsilon+2*\pointoffset*cos(\t))*cos(\t)},
       {(1+2*\ballepsilon+2*\pointoffset*cos(\t))*sin(\t)}) -- cycle;
  \draw[blue!65!black,line width=0.8pt]
    (a) circle (0.5);
  \filldraw[fill=blue!35,draw=blue!65!black,line width=0.7pt]
    (p) circle (\ballepsilon);

  \draw[->,black]
    (a) -- ({0.5*cos(210)},{0.5*sin(210)})
    node[pos=0.45,above=-20pt] {$1/2$};
  \draw[->,black] (p) --
    ({\pointoffset+\ballepsilon*cos(120)},{\ballepsilon*sin(120)})
    node[above left=1pt] {$\varepsilon$};

  \draw[dashed,line width=0.8pt]
    (c) circle (\enclosingradius);
  \draw[->,black] (c) --
    ({1.5*\pointoffset+\enclosingradius*cos(-25)},
     {\enclosingradius*sin(-25)})
    node[midway,below=6pt] {$R$};

  \fill (a) circle (1.2pt);
  \node[above=4pt] at (a) {$a$};

  \fill (p) circle (0.9pt);
  \node[anchor=north east,inner sep=1pt,
    xshift=1pt,yshift=-7pt] at (p) {$a+x$};

  \fill (c) circle (1.2pt);
  \node[anchor=south west,inner sep=1pt,
    xshift=-1pt,yshift=4pt] at (c) {$a+3x/2$};
\end{tikzpicture}
\small
\caption{The small blue ball $\overline B(a+x,\varepsilon)$ lies inside
$B(a,1/2)$. Centres in the orange region have cuts removing at least one
point of the small ball. The dashed circle, centred at $a+3x/2$ with
radius $R$, encloses the orange region.}
\label{fig:forbidden-centres}
\end{figure}

Choose $N:=\lceil2^{d-1}/W\rceil$ centres independently and uniformly at
random in $[0,2)^d$, and repeat them with period $2\Z^d$.
They are distinct with probability one. Apply the construction above.

Fix one sampled centre $a$ and condition on its position. For a point
$a+x$ with $\|x\|<r$, the volume bound shows that each other sampled centre
has a periodic copy whose cut removes a point of
$\overline B(a+x,\varepsilon)$ with probability at most $W/2^d$.
There are fewer than $2^{d-1}/W$ other sampled centres.
By union bound, $\overline B(a+x,\varepsilon)$ is therefore contained in
$A_a$ with probability at least $1/2$.
The expected volume of the set of such points $a+x$ is at least $v_dr^d/2$.
These sets are disjoint subsets of $A_\varepsilon$.
By periodicity, the expected density of $A_\varepsilon$ is at least
\[
\frac{N v_dr^d}{2^{d+1}}
\ge\frac{v_dr^d}{4W}
= \frac{r^d}{4R^d}
=\frac14\left(\frac{2}{3\sqrt3}\right)^d
\left(\frac{1-2\varepsilon}{1+2\varepsilon}\right)^d.
\]
Some choice of the $N$ centres therefore yields the desired set $A$.
\end{proof}

\subsection*{Statement of AI use}

The initial proof of Theorem~\ref{thm:intro-upper-bound} was found using ChatGPT 6.1 Sol and a different simplified version appeared in \cite{davies2026measurable} before being removed for the present paper.
We thank Ilya Hoffman for bringing to our attention their paper \cite{Hoffman2026}, which appeared on Zenodo before we obtained the initial similar proof.
None of the original proof ideas are due to the author.
We just simplified the proof to obtain the one presented in the present paper.
ChatGPT 6.1 Sol was used to make an early version of Section 2 and to do some editing.

\bibliographystyle{plain}
{\small
\bibliography{ColourRd}}

\end{document}